\documentclass[a4paper,12pt,reqno]{amsart}
\usepackage[T1]{fontenc}
\usepackage{lmodern}
\usepackage[margin=2.5cm]{geometry}
\usepackage{xurl}
\usepackage{tikz}
\usetikzlibrary{arrows.meta}
\usepackage{amsmath,amssymb,booktabs,array,tabularx,hyperref}
\hypersetup{colorlinks=true,linkcolor=blue,citecolor=blue,urlcolor=blue}
\newtheorem{theorem}{Theorem}[section]
\newtheorem{lemma}[theorem]{Lemma}
\newtheorem{prop}[theorem]{Proposition}
\newtheorem{mainthm}{Theorem}

\newtheorem{corollary}[mainthm]{Corollary}
\numberwithin{equation}{section}
\newcommand{\Q}{\mathbb Q}
\newcommand{\Z}{\mathbb Z}
\newcommand{\F}{\mathbb F}
\newcommand{\eps}{\varepsilon}
\DeclareMathOperator{\rad}{rad}
\newcommand{\SL}{\operatorname{SL}}
\newcommand{\GL}{\operatorname{GL}}
\newcommand{\ord}{\operatorname{ord}}
\newcommand{\av}{\mathbb E}
\newcommand{\cost}{\mathcal C}
\newcommand{\sfracsum}{\mathcal F}
\newcommand{\sset}{\mathcal S}
\newcommand{\mucomp}{\mu_6}
\newcommand{\vol}{\mathcal V}
\hypersetup{
  pdftitle={Explicit abc inequalities via inter-universal Teichm\"uller theory},
  pdfauthor={Zhong-Peng Zhou}
}
\title[Explicit $\boldsymbol{abc}$ inequalities via IUT theory]{Explicit $\boldsymbol{abc}$ inequalities via\\ inter-universal Teichm\"uller theory}
\author{Zhong-Peng Zhou}
\address{Institute for Theoretical Sciences, Westlake University, Hangzhou 310030, China}
\email{zhouzhongpeng@westlake.edu.cn}
\date{}

\begin{document}
\begin{abstract}
\emph{This is a preliminary version.} 
Let $a,b,c$ be coprime positive integers \mbox{satisfying} $a+b=c$.
We use the \mbox{log-volume} estimates of the $\mu_6$-version of
inter-universal Teichm\"uller theory to prove
\[
 \log c<\log\rad(abc)+6(\log c)^{2/3}.
\]
\end{abstract}
\maketitle
\tableofcontents
\section{Introduction}

For a positive integer $m$ let $\rad(m)=\prod_{p\mid m}p$.
All logarithms are natural. Our main result is the following explicit
$abc$ inequality over $\Q$.

\begin{mainthm}\label{A}
Let $a,b,c$ be coprime positive integers satisfying $a+b=c$. Then
\begin{equation}\label{eq:goal}
 \log c<\log\rad(abc)+6(\log c)^{2/3}.
\end{equation}
\end{mainthm}

Theorem~\ref{A} gives an explicit constant for every exponent $1+\eps$.

\begin{corollary}\label{B}
Let $a,b,c$ be as in Theorem~\ref{A}. For every $\eps>0$ we have
\[
 c<\exp\!\bigl(32\eps^{-2}(1+\eps)^3\bigr)\rad(abc)^{1+\eps}.
\]
\end{corollary}

The next estimate shows how the error depends on the smaller summand.

\begin{mainthm}\label{C}
There exist constants $K>0$ and $c_0\ge3$ such that, for all coprime
positive integers $a,b,c$ satisfying $a+b=c$, $a\le b$ and $c\ge c_0$, we have
\[
 \log c<\log\rad(abc)+K\left(\sqrt{\log c\,\log\log c}
                    +\bigl(\log c\,\log(c/a)\bigr)^{1/3}\right).
\]
\end{mainthm}

For bounded $b/a$, the error in Theorem~\ref{C} is
$O(\sqrt{\log c\,\log\log c})$. Proposition~\ref{prop:support}
deals with triples for which $abc$ has few small prime divisors.

\subsection{From the product to the largest term}
Theorem~A of \cite{Z} bounds the first term on the right of
\[
 \log c-\log\rad(abc)
 =\tfrac13\bigl(\log(abc)-3\log\rad(abc)\bigr)
   +\tfrac13\log\bigl(c^2/(ab)\bigr).
\]
When $a=1$, the last term alone is asymptotic to $\tfrac13\log c$.
We must therefore increase the coefficient of $\log c$.

For the Frey--Hellegouarch curve $E_0$ attached to $a+b=c$, the pole
order of $j(E_0)$ at each odd $p\mid abc$ is $2v_p(abc)$. Dividing by six
as in \eqref{W} gives $\log a,\log b,\log c$ equal weights of $1/3$. We choose the rational
$2$-isogeny $E_0\to E_c$ that doubles the orders at odd primes dividing
$c$ and halves them at those dividing $ab$.

\begin{figure}[!ht]
  \centering
  \begin{tikzpicture}[
    x=34pt,y=-26pt, font=\small,
    every node/.style={inner sep=1.2pt,outer sep=.6pt},
    branch/.style={-{Stealth[length=3.6pt,width=3.2pt]},line width=.50pt},
    up/.style={branch,draw=blue!50!black,line width=.82pt},
    back/.style={branch,draw=black!65,dash pattern=on 2pt off 1.8pt},
    title/.style={font=\small},
    order/.style={text height=7.4pt,text depth=1.3pt}
  ]
    \node[title] at (-5.93,-.80) {Degree $N$};
    \node[title] at (-4.4,-.80) {Paths};
    \node[title] at (0,-.80) {Pole orders at $v$};
    \node[title] at (5.25,-.80) {Weight of $c$};
    \draw[black!65,line width=.4pt] (-6.63,-.42) -- (6.30,-.42);
    \foreach \level/\degree/\countpaths/\weight in
      {0/1/1/{1/3},1/2/1/{2/3},2/4/2/{5/6},3/8/4/{11/12},4/16/8/{23/24}}{
      \node[order] at (-5.93,\level) {$\degree$};
      \node[order] at (-4.4,\level) {$\countpaths$};
      \node[order] at (5.25,\level) {$\weight$};
    }
    \node[order] at (-.84,0) {$E_0\colon$};
    \node[order] at (-.84,1) {$E_c\colon$};
    \node[order] (start) at (0,0) {$2e$};
    \node[order] (first) at (0,1) {$4e$};
    \draw[up] (start) -- (first);
    \draw[back] (first.east) .. controls (.98,1) and (.98,0) .. (start.east);
    \node[anchor=west,text=black!70,font=\footnotesize] at (.88,.50) {dual (excluded)};
    \foreach \pos/\val [count=\i] in {-2/8e,2/2e}
      \node[order] (second\i) at (\pos,2) {$\val$};
    \foreach \pos/\val [count=\i] in {-3/16e,-1/4e,1/e,3/e}
      \node[order] (third\i) at (\pos,3) {$\val$};
    \foreach \pos/\val [count=\i] in
      {-3.5/32e,-2.5/8e,-1.5/2e,-.5/2e,.5/{e/2},1.5/{e/2},2.5/{e/2},3.5/{e/2}}
      \node[order] (fourth\i) at (\pos,4) {$\val$};
    \draw[up] (first) -- (second1);
    \draw[up] (second1) -- (third1);
    \draw[up] (third1) -- (fourth1);
    \foreach \from/\dest in
      {first/second2,second1/third2,second2/third3,second2/third4,
       third1/fourth2,third2/fourth3,third2/fourth4,third3/fourth5,
       third3/fourth6,third4/fourth7,third4/fourth8}
      \draw[branch] (\from) -- (\dest);
  \end{tikzpicture}%
  \caption{Paths of $2$-isogenies. The heavier arrows double the pole
  order at $v$. The weight of $c$ is the row mean divided by $6e$.}
  \label{fig:paths}
\end{figure}
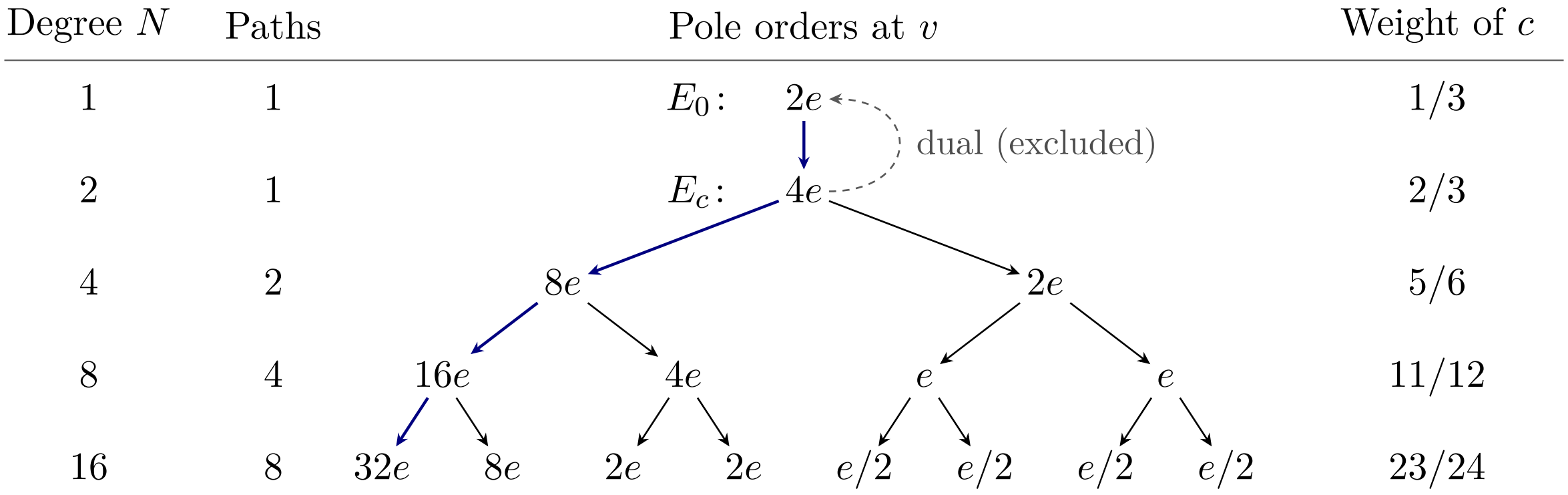

Of the three $2$-isogenies from $E_c$, the dual leads back to $E_0$.
From $E_c$ onwards we omit the dual at each step and follow both other branches.
Figure~\ref{fig:paths} shows the pole orders at a fixed place $v$ of
$\overline{\Q}$ above an odd prime $p\mid c$, with $v(p)=1$ and $e=v_p(c)$.

From $E_c$ the three maps give orders $8e,2e,2e$. Only one of the
two arrows to $2e$ is the dual. The remaining orders average to $5e$,
giving $c$ weight $5/6$. The doubling branch can depend on $v$.
For $n\ge1$, averaging over all $2^{n-1}$ paths of degree $N=2^n$ gives
weights $(t,t,1-2t)$ with $t=1/(3N)$ (Lemma~\ref{orders}).

Later curves need not be defined over $\Q$. In the log-volume estimates
\cite{MFHMP,Z}, the field of moduli of each endpoint determines the local
weights. We lift the sums to a common field before averaging
(Sections~\ref{sec:comparison} and~\ref{sec:average}). For an auxiliary
prime $\ell$, ramification contributes $O(N\ell)$ to the error.

\subsection{The choice of triple}
The comparison omits an odd prime $p$ of exponent $e>0$ in the product
when $\ell=p$ or $\ell\mid e$. We average over $\ell$ to limit this loss.
In Section~\ref{sec:triples} we use both $a+b=c$ and the identity
$b^2+4ac=(a+c)^2$ as in \cite[\S2.4]{MM}. Giving the square the largest
weight contributes nearly $2\log(a+c)$. The radical grows by a factor
of at most $\rad(a+c)$, leaving a saving of $\log(a+c)-\log\rad(a+c)$
to cover omissions at repeated prime factors of $a+c$.

For primes $\ell$ of size $X$, taking $N$ and $X$ of order $(\log c)^{1/3}$
balances the errors $(\log c)/N$, $(\log c)/X$ and $NX$.
For $a\le b$ the first term falls to $\log(c/a)/N$. Rebalancing gives
Theorem~\ref{C} (Section~\ref{sec:asym}). Section~\ref{sec:explicit} proves
Theorem~\ref{A} and Corollary~\ref{B}. We use the prime estimates of
Rosser and Schoenfeld \cite{RS} without assuming the Riemann hypothesis.

\medskip
\noindent\textbf{Computational data and software.}\enspace
For a CSV copy of Table~\ref{tab:windows} and two Python implementations
of the endpoint tests in Appendix~\ref{app:finite}, see~\cite{software}.

\medskip
\noindent\textbf{Use of AI.}\enspace
The author used generative AI to help develop the arguments, revise
the exposition, and write and test the verification programs.
\newpage
\section{Local orders along the isogenies}\label{sec:orders}

Figure~\ref{fig:paths} gives $c$ the largest weight. When $a\le b$,
we also have $c/2\le b<c$, so $\log b$ is within $\log2$ of $\log c$.
In Proposition~\ref{orig} we exploit this by averaging the construction
in Figure~\ref{fig:paths} with the one that gives $b$ the largest weight.

Let $x,y,z$ be coprime positive integers satisfying $x+y=z$.
Let $r\in\{y,z\}$ denote the entry that is to receive the larger
weight. For $(x,y,z)=(a,b,c)$ the two choices are $r=z=c$ as in
Figure~\ref{fig:paths} and $r=y=b$. We use $x,y,z$ because we shall
also apply the construction to the quadratic triple in
Proposition~\ref{quad}.

Start with $E_0\colon Y^2=X(X-x)(X-z)$. The choice of $r$ determines
the first step, a rational $2$-isogeny $E_0\to E_r$, where
\[
 E_y=E_0/\langle(0,0)\rangle,\qquad
 E_z=E_0/\langle(x,0)\rangle.
\]
Fix $n\ge1$ and put $N=2^n$. Keeping $r$ fixed, we take $n-1$ further
steps over $\overline{\Q}$. If the preceding map was $\varphi\colon B\to B'$,
we exclude the kernel of the dual. We can identify this subgroup
directly, since $\widehat\varphi\circ\varphi=[2]$ gives
$\ker\widehat\varphi=\varphi(B[2])$. Of the three subgroups of order
two on $B'$, two remain. We take both quotients and continue in this
way on each branch.

This gives $2^{n-1}$ paths of degree $N$. Write $A$ for the endpoint of
a path. We give all paths equal weight, counting them separately even
if their endpoints are isomorphic.

We now compute the mean pole order of $j(A)$ at a fixed place $v$
above $p$. Normalize $v$ by $v(p)=1$, so that extending the field
leaves the pole order unchanged. For an elliptic curve $B$ write
$m_v(B)=\max\{0,-v(j(B))\}$, with $m_v(B)=0$ if $j(B)=0$.

Put $P=xyz$ and $R_P=\log\rad(P)$. At odd primes the initial order
is $2v_p(P)$. To use the same formula at $2$, we first remove up to
four powers of $2$ from the even entry. Set
\[
 \widehat s=s/\gcd(s,16)\quad(s=x,y,z),\qquad
 u_p=v_p(\widehat x\widehat y\widehat z).
\]
Thus $u_2=\max\{v_2(P)-4,0\}$ and $u_p=v_p(P)$ for odd $p$.
By \cite[Lemma~2.6(i),(ii)]{Z} applied to $(x,-z,-y)$ we have
$m_v(E_0)=2u_p$ at every prime.

\begin{lemma}\label{orders}
Fix a place $v$ of $\overline{\Q}$ above $p$. If $u_p=0$, then $m_v(A)=0$
for every path. Suppose $u_p>0$ and let $h$ be the number of consecutive
steps at the start of the path that double the pole order at $v$. Then
\[
 m_v(A)=2^{2h+1-n}u_p .
\]
If $p\nmid r$, then $h=0$. If $p\mid r$, then
\[
 \Pr(h=i)=2^{-i}\quad(1\le i<n),\qquad \Pr(h=n)=2^{1-n}.
\]
In particular, with $t=1/(3N)$, we have
\begin{equation}\label{eq:mean}
 \tfrac16\av_{\rm path}m_v(A)=\sigma_p u_p,\qquad
 \sigma_p=\begin{cases}1-2t & p\mid r,\\ t & p\nmid r.\end{cases}
\end{equation}
\end{lemma}
\begin{proof}
Potentially good reduction is preserved under isogeny, which settles the
case $u_p=0$. At a pole, after a finite extension we can work with a Tate
curve of parameter $q$. The three quotients of degree two have parameters
$q^2,\sqrt q,-\sqrt q$ by \cite[Theorem~A.1]{DD}. Since the pole order is
$v(q)$, exactly one quotient doubles the order and the other two halve it.

To determine which orders double at the first step, we compute
$j(E_y)$ and $j(E_z)$. After translating the chosen point to $(0,0)$, the source has the form
$Y^2=X(X-\alpha)(X-\beta)$. The functions
\[
 X'=X-\alpha-\beta+\alpha\beta/X,\qquad
 Y'=Y(1-\alpha\beta/X^2)
\]
give a map of degree two with kernel generated by $(0,0)$ and image
\[
 (Y')^2=X'\bigl((X')^2+2(\alpha+\beta)X'+(\alpha-\beta)^2\bigr).
\]
Substituting $(\alpha,\beta)=(x,z)$ and $(-x,y)$, respectively, gives
\[
 j(E_y)=\frac{16(y^2+16xz)^3}{xzy^4},\qquad
 j(E_z)=-\frac{16(z^2-16xy)^3}{xyz^4}.
\]
For odd $p\mid P$ the expression inside either cube is a unit by
coprimality. In the denominator of $j(E_r)$ the chosen entry $r$
occurs to the fourth power and the other two to the first power.
This gives order $4u_p$ if $p\mid r$ and $u_p$ otherwise.

At $p=2$ we need only consider $u_2>0$. If $2\mid r$, then
$32\mid r$ and the other entries are odd, so the expression inside the
corresponding cube has valuation four. The pole order is then
$4v_2(r)-16=4u_2$. If $2\nmid r$, the expression is odd and the pole
order is $v_2(P)-4=u_2$. Thus at every pole the first step doubles the
order precisely when $p\mid r$.

We can now read off the branches in Figure~\ref{fig:paths}.
After a doubling $q\mapsto q^2$, the three possible parameters are
$q^4,q,-q$. The dual takes us back to $q$, so we retain $q^4$ and
$-q$. In particular, $q$ and $-q$ have the same valuation but
correspond to different choices of kernel.
After a halving, the dual is the unique map that would
double the order. Both remaining maps halve it again. Thus a path
with $h$ initial doublings has $n-h$ subsequent halvings, and its
final pole order is $2u_p\cdot 2^h/2^{n-h}$.

For $p\mid r$, stopping at $h=i<n$ requires $i-1$ further doublings
and then a halving. Reaching $h=n$ requires $n-1$ further doublings.
This gives the stated probabilities, also for $n=1$. Hence
\[
 \av_{\rm path}4^h
 =\sum_{i=1}^{n-1}2^i+2^{n+1}=3N-2
 \qquad(p\mid r).
\]
For $p\nmid r$ the mean is $1$. Since $m_v(A)/6=4^h u_p/(3N)$,
these two means give \eqref{eq:mean}.
\end{proof}
\section{The comparison over the field of moduli}\label{sec:comparison}

The first quotient $E_r$ is defined over $\Q$, but later quotients
may have irrational $j$-invariant. The explicit estimate in
\cite[Proposition~1.10]{Z} treats only the case of rational $j$.
We therefore start from \cite[Proposition~1.9]{Z}, which allows an
arbitrary field of moduli. We first bound a sum of pole orders for
one endpoint $A$. In Section~\ref{sec:average} we average this bound
over paths with the same first step.

In this section and the next, suppose $z>9$. This excludes the
permutations of $(1,1,2)$ and $(1,8,9)$ in \cite[Lemma~2.6(iii)]{Z}.
Keep the first step $E_0\to E_r$ and the degree $N$ fixed.
For a prime $\ell\ge17$ and a path ending at $A$, put
\[
 F=\Q(i,E_r[3N]),\qquad K=F(A[\ell]),\qquad L=\Q(j(A)).
\]
We define $A$ over $F$ and estimate ramification in $K$. Both fields
are common to all paths with the chosen first step (Lemma~\ref{field}).
The field of moduli $L$ can vary with $A$ and determines the weights
of the places above each prime.

For the local comparison we need poles away from $\ell$ whose
integer orders in $F$ are prime to $\ell$. By Lemma~\ref{orders},
with $v(p)=1$ each pole order is $u_p$ times a power of two. Since
$\ell$ is odd, this leads to the same selection for all paths,
\[
 \sset_\ell=\{p:u_p>0,\ p\ne\ell,\ \ell\nmid u_p\}.
\]
The proof of Lemma~\ref{field} verifies coprimality in $F$.

We select all places of $L$ above the primes in $\sset_\ell$. For each
finite place $v\mid p$ of $L$, write
\[
 w_v=\frac{[L_v:\Q_p]}{[L:\Q]},\qquad
 m_v=\begin{cases}m_v(A)&p\in\sset_\ell,\\0&\text{otherwise}.\end{cases}
\]
There are two kinds of weights here. The coefficient $\sigma_p$ in
\eqref{eq:mean} comes from averaging over paths at a fixed place.
For a single endpoint, the weights $w_v$ instead average over all
places above $p$ and sum to one. Our aim is to bound
\[
 Q_A=\sum_p\sum_{v\mid p}w_vm_v\log p .
\]

\subsection{Initial data for the endpoint}

\begin{lemma}\label{field}
For every endpoint $A$ we have $K=\Q(i,E_r[3N\ell])$.
If $\sset_\ell\ne\varnothing$ and $j(A)$ lies outside the four exceptional
values of \cite[Proposition~2.2]{Z}, the selected places of $L$ give
$\mucomp$-initial $\Theta$-data for $A/F$ in the sense of \cite{MFHMP}.
\end{lemma}
\begin{proof}
Let $H$ be the kernel of the map $E_r\to A$ along the path.
Since $|H|=N/2$, we have $H\subseteq E_r[N/2]\subseteq E_r(F)$.
Thus the quotient map $E_r\to A=E_r/H$ is defined over $F$.

The factor $3$ in $3N$ ensures that $A[6]\subseteq A(F)$.
Indeed, lift any point of $A[6]$ to
$P'\in E_r(\overline{\Q})$. Then $6P'\in H$, so $3NP'=0$ and
$P'\in E_r(F)$.

On $\ell$-torsion the quotient map is an isomorphism, since $\ell$ is odd.
Thus
\[
 K=F(E_r[\ell])=\Q(i,E_r[3N\ell]).
\]
In particular both $F$ and $K$ are Galois over $\Q$ and are independent
of the continuation of the path.

Suppose now that the selection is nonempty and $j(A)$ is nonexceptional.
We check the hypotheses of \cite[Lemma~1.6]{Z} for the once-punctured
elliptic curve $A\setminus\{0\}$ over $F$. The field $F$ contains $i$.
The first rational isogeny identifies $E_0[3]$ with $E_r[3]$ as Galois
modules. Hence $F$ contains $\Q(i,E_0[3])$, over which $E_0$ is semistable
by \cite[Lemma~2.6(ii)]{Z}. Semistability passes through the isogeny
$E_0\to A$ over $F$.

An isomorphism between two once-punctured elliptic curves extends to
their smooth completions and sends the missing point to the missing point.
Thus $L$ is the field of moduli by \cite[Proposition~2.1(v)]{Z}.
The orders of $\GL_2(\Z/N\Z)$ and $\GL_2(\F_3)$ have no prime divisors
other than $2$ and $3$. It follows that $[F:\Q]$ is prime to $\ell$,
and $F/L$ is Galois of degree prime to $\ell$.

Let $w$ be a place of $F$ over $p\in\sset_\ell$. By Lemma~\ref{orders},
$j(A)$ has a pole at $w$, so semistability gives multiplicative reduction.
In the integer-valued normalization at $w$ the order of the Tate
parameter is
\[
 e(w/p)\,2^{2h+1-n}u_p,
\]
where $h$ is computed at $w$. This integer is prime to $\ell$, since
$e(w/p)$ divides $[F:\Q]$ and $\ell\nmid u_p$. We also have $p\ne\ell$
by the choice of $\sset_\ell$.

To determine the image on $\ell$-torsion, we first work with $E_0$
over $\Q$, where the rational isogeny criterion applies. We will
then transfer the result to $A$ over $F$. The product $P$ has an odd prime
divisor, since $(1,1,2)$ is the only primitive positive triple supported
at $2$. Such a divisor occurs in the denominator of $j(E_0)$. Moreover,
any $p\in\sset_\ell$ gives a pole of $j(E_0)$ of order $2u_p$ prime to
$\ell$. Thus \cite[Proposition~2.3(c) and Corollary~2.4]{Z} give the full
image $\GL_2(\F_\ell)$ over $\Q$.

On restriction to $F$ the image is a
normal subgroup of index dividing $[F:\Q]$. Each elementary unipotent
matrix has trivial image in the quotient, whose order is prime to
$\ell$. These matrices generate $\SL_2(\F_\ell)$, so the image over $F$
contains $\SL_2(\F_\ell)$. The composite isogeny of degree $N$ identifies
$E_0[\ell]$ with $A[\ell]$ over $F$, giving the same conclusion for $A$.

Finally, \cite[Proposition~2.2]{Z} supplies the required $K$-core for
the punctured curve over $K$. We can now apply \cite[Lemma~1.6]{Z}.
\end{proof}

\subsection{The log-volume comparison}

Put $J=(\ell-1)/2$. We first treat the endpoints with nonempty
selection and nonexceptional $j$-invariant. By Lemma~\ref{field}
the initial data are then available. Denote by $\vol_{p,j}$ the signed log-volume
$-|\log(\Theta)|_{v_p,j}$ of \cite[Definition~1.8]{Z}, and by
$\vol_{\infty,j}$ its archimedean counterpart.

To identify the quantity $\log(q)$ in the comparison with $Q_A$,
we must account for two normalizations. We used
$v(p)=1$ in defining $m_v$, whereas \cite{Z} uses the integer-valued
valuation $\ord_v=e(v/p)v$ on $L_v$. For each $v\mid p$
the parameter $q_v$ of \cite[Definition~1.7]{Z} satisfies
$\ord_v(q_v)=e(v/p)m_v$, with $q_v=1$ off the selection.
Writing $f(v/p)$ for the residue degree and using
$e(v/p)f(v/p)=[L_v:\Q_p]$, we obtain from \cite[(1.3)]{Z}
\[
 \log(q)=\frac{1}{[L:\Q]}\sum_p\sum_{v\mid p}
 f(v/p)\ord_v(q_v)\log p
 =\sum_p\sum_{v\mid p}w_vm_v\log p=Q_A .
\]
The comparison \cite[Proposition~1.9, (1.7)]{Z}, with the log-volume
expanded as in \cite[(1.4)--(1.6)]{Z}, now reads
\begin{equation}\label{theta}
 -\frac{Q_A}{2\ell}
 \le\frac1J\sum_{j=1}^J
 \left(\vol_{\infty,j}+\sum_p \vol_{p,j}\right).
\end{equation}

\subsection{Weights and rounding}

Let $e_p$ be the ramification index of $K/\Q$ at $p$ and $d_p$ the
valuation of the local different, normalized by $v_p(p)=1$.
Since $K/\Q$ is Galois, these two quantities are the same above every
$v\mid p$ of $L$. The orders $m_v$ can still vary with $v$.
The terms $a_p,b_p$ below depend only on $p$ and $e_p$, while
$f_\ell$ records the fractional parts introduced by rounding at each
place. Put
\[
 a_p=\frac{1+\lfloor e_p/(p-1)\rfloor}{e_p},\qquad
 b_p=\max_{i\in\Z_{\ge0}}(i-p^i/e_p),\qquad
 f_\ell(s)=\frac1J\sum_{j=1}^J\{j^2s/\ell\},
\]
where braces denote fractional parts. We also write
\[
 D_\ell=\ell^2+\ell-12,\qquad
 A_\ell=\frac{\ell(\ell+5)}{D_\ell},\qquad
 B_\ell=\frac{4\ell}{D_\ell}.
\]

\begin{prop}\label{weighted}
For every endpoint $A$ we have
\begin{equation}\label{W}
 \tfrac16 Q_A\le
 A_\ell\left(\log\pi+\sum_p(d_p+a_p+b_p)\log p\right)
 +B_\ell\sum_p\sum_{v\mid p}w_v f_\ell(m_v/2)\log p .
\end{equation}
\end{prop}
\begin{proof}
We begin with the endpoints for which \eqref{theta} holds. Our first
task is to bound $\vol_{p,j}$. Its definition averages over tuples of
places above $p$. Only the last place in a tuple will contribute a
pole order, so we can sum out the other places once we have treated
the rounding.

For a fixed $p$ the local degrees $[L_v:\Q_p]$ sum to $[L:\Q]$.
The denominator in the average \cite[(1.4)]{Z} is therefore
$[L:\Q]^{j+1}$. A tuple $(v_0,\ldots,v_j)$ above $p$ has weight
$\prod_{i=0}^jw_{v_i}$.

Fix such a tuple and put $\xi=j^2m_{v_j}/(2\ell)$.
The contribution of the different in \cite[Lemma~1.1(iii)]{Z} is $jd_p$, since it
is the sum of $j+1$ equal exponents less their maximum.
By \cite[Lemma~1.4(ii)]{Z} the local upper bound for this tuple,
divided by $\log p$, is
\begin{equation}\label{rounding}
 \left\lceil\max\{jd_p+(j+1)a_p,(j+1)v_p(2p)\}-\xi\right\rceil+(j+1)b_p .
\end{equation}
Here the integer-valued order of $q_{v_j}$ in the chosen completion
of $K$ is $e_pm_{v_j}$. By \cite[(1.2)]{Z} it is divisible by $2\ell$,
so $\xi\in e_p^{-1}\Z$. This divisibility holds in $K$.
At a selected place, the order prime to $\ell$ in Lemma~\ref{field}
is measured in $F$, before adjoining $A[\ell]$.

If the first term attains the maximum, the expression inside the
ceiling lies in $e_p^{-1}\Z$. Rounding up adds at most $1-1/e_p\le d_p$
by \cite[Lemma~1.2]{Z}. If the second term attains the maximum,
rounding up adds exactly $\{\xi\}$. In this case we use
\[
 d_p+a_p\ge (1-1/e_p)+(v_p(2)+1/e_p)=v_p(2p).
\]
Thus in either case \eqref{rounding} is at most
$(j+1)(d_p+a_p+b_p)-\xi+\{\xi\}$.

In Definition~1.8 of \cite{Z} only the last place enters $\xi$.
We can now sum over the first $j$ places, since their weights sum to
one in each coordinate. This leaves
\[
 \frac{\vol_{p,j}}{\log p}
 \le (j+1)(d_p+a_p+b_p)
 -\frac{j^2}{2\ell}\sum_{v\mid p}w_vm_v
 +\sum_{v\mid p}w_v\left\{\frac{j^2m_v}{2\ell}\right\}.
\]
The second term recovers the contribution of $p$ to $Q_A$ up to
the factor $-j^2/(2\ell)$. In the last term the fractional part
must be taken \emph{before} averaging over the places, since the
orders $m_v$ can differ.

For $1\le j\le J$ the means of $j+1$ and $j^2/(2\ell)$ are
$(\ell+5)/4$ and $(\ell+1)/24$, respectively. The mean archimedean
contribution is at most $(\ell+5)\log\pi/4$ by \cite[Lemma~1.5]{Z}.
Substituting these bounds into \eqref{theta} and collecting the terms
in $Q_A$ on the left gives the coefficient
\[
 \frac{\ell+1}{24}-\frac{1}{2\ell}=\frac{D_\ell}{24\ell}.
\]
Multiplication by $4\ell/D_\ell$ yields \eqref{W}.

Finally, the right side of \eqref{W} is at least $\log\pi$ since
$a_p\ge1/e_p$, $b_p\ge-1/e_p$ and $A_\ell>1$.
An empty selection gives $Q_A=0$. The four exceptional $j$-invariants
in \cite[Proposition~2.2]{Z} are rational with reduced denominators at most
$125$, so $Q_A/6\le\log(125)/6<\log\pi$ in these cases as well.
\end{proof}
\section{Averaging over the paths}\label{sec:average}

For now keep $r$ and $\ell$ fixed. By Lemma~\ref{field}, the field
$K=\Q(i,E_r[3N\ell])$ is the same for every path. Thus the first
term on the right of \eqref{W} needs only one estimate. The pole
orders on the left and the fractional parts on the right depend on
the path, and we shall average them separately.

\subsection{Ramification}
Put $E=3N\ell$, so $K=\Q(i,E_r[E])$. Away from $2,3,\ell$ we
shall see that $e_p\mid E$. At each prime dividing $P$, the radical
already contributes $\log p$. To estimate what remains, we separate
the term $v_p(e_p)$ and use an upper bound $X$ for $e_p$. Write
$y_+=\max\{y,0\}$ for real $y$ and define
\[
 c_p(X)=\left(\frac1{p-1}+
       \max_{i\in\Z_{\ge0}}\left(i-\frac{p^i}X\right)\right)_+,
 \qquad \cost(X)=\sum_p c_p(X)\log p\qquad(X\ge1).
\]
Successive terms in the maximum differ by
$1-(p-1)p^i/X$. If $p>X+1$, the maximum occurs at $i=0$ and
$c_p(X)=0$. We collect the local bounds and the extra terms from
$2,3,\ell$ in
\begin{equation}\label{eq:G}
 G_\ell=A_\ell\bigl(\log\pi+(7n-1)\log2+3\log(3\ell)+\cost(E)\bigr).
\end{equation}

\begin{lemma}\label{ram}
If $\sset_\ell\ne\varnothing$, then
\[
 A_\ell\left(\log\pi+\sum_p(d_p+a_p+b_p)\log p\right)
 \le A_\ell R_P+G_\ell .
\]
The inequality remains valid if the sum defining $\cost(E)$ in
\eqref{eq:G} is restricted to $p\mid6\ell P$.
\end{lemma}
\begin{proof}
By \cite[Lemma~1.2]{Z}, $d_p\le1-1/e_p+v_p(e_p)$.
Since $a_p\le1/e_p+1/(p-1)$, for $e_p\le X$ we obtain
\[
 d_p+a_p+b_p\le1+v_p(e_p)+c_p(X).
\]
When $p>2$ is unramified, the exact contribution is zero, since
$d_p=0$, $a_p=1$ and $b_p=-1$.

Suppose first that $p\nmid6\ell$. At $p$ the curve $E_0$ has good
reduction if $p\nmid P$ and multiplicative reduction if $p\mid P$.
The same holds for $E_r$ by isogeny.
In the first case $K$ is unramified at $p$ by the
N\'eron--Ogg--Shafarevich criterion. In the second case the Tate
description of the $E$-torsion gives $e_p\mid E$, since the curve
becomes split multiplicative over an unramified extension and $p\nmid E$.
Thus $v_p(e_p)=0$. For $p\mid P$ the term $1$ in the local bound
is supplied by $R_P$, leaving at most $c_p(E)\log p$.

For the three remaining primes we claim the bounds
\begin{equation}\label{ramtab}
\begin{array}{c|ccc}
 p&2&3&\ell\\ \hline
 e_p\ \text{at most}&2^{3n-2}E&3E&\ell E\\
 v_p(e_p)\ \text{at most}&4n+1&1&1
\end{array}.
\end{equation}
To see this, separate the odd part of the torsion field by setting
\[
 K_0=\Q(i,E_0[3\ell])=\Q(i,E_r[3\ell]).
\]
The equality follows from the rational isogeny of degree two.
We apply \cite[Lemma~2.6(iii),(iv)]{Z} to $(x,-z,-y)$.
Indeed, $\ell\ge17$, the selection is nonempty, and $z>9$ excludes
both exceptional triples. In $K_0/\Q$ the ramification indices at
$2,3,\ell$ are at most $6\ell,6\ell,3\ell(\ell-1)$, respectively,
and their valuations at the corresponding primes are at most $4,1,1$.

It remains to adjoin $E_r[N]$ to $K_0$. The kernel of the dual
of $E_0\to E_r$ gives a rational point of order two on $E_r$.
Its stabilizer in $\GL_2(\F_2)$ has order two, and the kernel of
reduction of $\GL_2(\Z/N\Z)$ modulo two has order $(N/2)^4$.
Hence $[K:K_0]$ divides $2(N/2)^4=2^{4n-3}$. At $2$ this gives
\[
 e_2\le6\ell\,2^{4n-3}=2^{3n-2}E,\qquad
 v_2(e_2)\le4+(4n-3)=4n+1 .
\]
At an odd prime the additional ramification index is one in the
case of good reduction, and divides $N$ in the multiplicative case
by \cite[Proposition~2.1(iv)]{Z}. This gives the last two columns
of \eqref{ramtab}.

For an integer $j\ge0$ we have $c_p(p^jE)\le c_p(E)+j$.
Indeed, for $i\ge j$ replace $i$ by $i-j$ in the maximum, and for
$i<j$ use $i+1/(p-1)\le j$.
The coefficient of $\log2$ beyond $c_2(E)$ is therefore at most
$1+(4n+1)+(3n-2)=7n$, of which one unit is already in $R_P$
because $P$ is even. At $3$ and $\ell$ the corresponding coefficients
are at most $1+1+1=3$ each. Summation gives the asserted bound,
with terms $c_p(E)\log p$ needed only for $p\mid6\ell P$.
\end{proof}

\subsection{The mean pole order}
Recall $t=1/(3N)$ and the weights $\sigma_p$ of \eqref{eq:mean}.
Write $S$ for the full weighted sum and $S_\ell^*$ for the part
omitted by the selection at $\ell$,
\[
 S=\sum_p\sigma_p u_p\log p,\qquad
 S_\ell^*=\sum_{p\notin\sset_\ell}\sigma_p u_p\log p .
\]
Each entry gets weight $t$, and $r$ gets the additional weight
$(1-2t)-t=1-1/N$. Hence
\[
 S=t\log(\widehat x\widehat y\widehat z)+(1-1/N)\log\widehat r .
\]
For the fractional parts in \eqref{W}, set
\[
 \sfracsum_\ell=
 \av_{\rm path}\sum_p\sum_{v\mid p}w_v f_\ell(m_v/2)\log p .
\]
In both sums the places $v$ belong to $L=\Q(j(A))$, which can vary
with $A$. To apply Lemma~\ref{orders} at a fixed place as the path
varies, we lift both sums to the common field $F$.
The total weight above each $v$
is unchanged, since
\[
 \sum_{\mathfrak p\mid v}
 \frac{[F_{\mathfrak p}:\Q_p]}{[F:\Q]}=w_v.
\]
The pole order too is unchanged, since we normalize by $v(p)=1$.
We may now average over all paths at each place of $F$ and then
sum over the places. By Lemma~\ref{orders} we obtain
\[
 \tfrac16\av_{\rm path} Q_A
 =\sum_{p\in\sset_\ell}\sigma_p u_p\log p
 =S-S_\ell^* .
\]
Averaging \eqref{W} and applying Lemma~\ref{ram} now yields
\begin{equation}\label{master}
 S-S_\ell^*\le A_\ell R_P+G_\ell+B_\ell\sfracsum_\ell .
\end{equation}
If the selection is empty, the left side vanishes and \eqref{master}
still holds.

There is one further average we shall use in Proposition~\ref{orig}.
Changing $r$ from $y$ to $z$ leaves $R_P$ and $G_\ell$ unchanged.
When we average \eqref{master} over these two choices, only
$\sfracsum_\ell$ needs averaging on the right. On the left the
weights of $(x,y,z)$ become
\[
 \tfrac12(t,1-2t,t)+\tfrac12(t,t,1-2t)
 =\bigl(t,(1-t)/2,(1-t)/2\bigr).
\]

\subsection{The fractional parts}
The bound $f_\ell(s)\le1$ would give $\sfracsum_\ell\le R_P$.
Repeated halving makes $s=m_v/2$ small. For $s<2$ we can
improve the bound $1$ to $1/2+s/4$.

\begin{lemma}\label{fractional}
For every real $s\ge0$,
\[
 f_\ell(s)\le\tfrac12+\tfrac1{12}(3-\ell^{-1})s
          \le\tfrac12+\tfrac14s .
\]
\end{lemma}
\begin{proof}
The case $s=0$ is immediate. Suppose $s>0$ and put $q(x)=sx^2/\ell$.
We first bound the integral mean of $\{q(x)\}$ on $[0,J]$.
The substitution $w=q(x)$ gives a weight proportional to $w^{-1/2}$.
On each interval $[i,i+d]$ with $i$ a nonnegative integer and
$0<d\le1$, the weighted mean of $w-i$ is at most $d/2$. Indeed, of
two points equidistant from the midpoint, the smaller one has the
larger weight. Splitting at the integers and including the final
partial interval gives
\[
 \frac1J\int_0^J\{q(x)\}\,dx\le\tfrac12 .
\]
To pass to the discrete mean, write $\{q(x)\}=q(x)-\lfloor q(x)\rfloor$.
The right endpoint sum for the nondecreasing function
$\lfloor q(x)\rfloor$ dominates its integral. Consequently
\begin{align*}
 f_\ell(s)-\frac1J\int_0^J\{q(x)\}\,dx
 &\le\frac1J\left(\sum_{j=1}^J q(j)-\int_0^J q(x)\,dx\right)\\
 &=\frac{s}{6\ell}\bigl((J+1)(2J+1)-2J^2\bigr)
 =\tfrac1{12}(3-\ell^{-1})s .
\end{align*}
This proves the lemma.
\end{proof}

For $p\in\sset_\ell$, Lemma~\ref{orders} gives $m_v/2=4^hu_p/N$.
When $p\nmid r$, we have $h=0$, and the contribution at $p$ to
$\sfracsum_\ell$, divided by $\log p$, is at most $1/2+u_p/(4N)$.
When $p\mid r$, the term in Lemma~\ref{fractional} that is linear
in $m_v$ grows like $4^h$, whereas the probability of $h$ decays
only as $2^{-h}$. We therefore split the paths at $h=\lfloor n/2\rfloor$,
where $4^h$ is comparable to $N$. Put $k=2^{\lfloor n/2\rfloor}$.
Use Lemma~\ref{fractional} up to this cutoff and $f_\ell\le1$ beyond it.
By Lemma~\ref{orders},
\[
 \sum_{i=1}^{\lfloor n/2\rfloor}4^i\Pr(h=i)=2k-2,\qquad
 \Pr(h>\lfloor n/2\rfloor)=1/k .
\]
Thus the mean at such a prime, again omitting $\log p$, is at most
$1/2+(2k-2)u_p/(4N)+1/(2k)$.
Summing these bounds and enlarging the sums to all prime divisors of
$P$ gives
\begin{equation}\label{frbound}
 \sfracsum_\ell
 \le\tfrac12 R_P+
 \frac{\log(P/r)+(2k-2)\log r}{4N}
 +\frac{\log\rad(r)}{2k}.
\end{equation}
\section{The two choices of triple}\label{sec:triples}

We return to $a+b=c$ and take $a\le b$. Write
\[
 M=\log c,\qquad R=\log\rad(abc),\qquad U=\log(c/a),\qquad T=M^{1/3}.
\]
We want to bound $M-R$. For Theorem~\ref{A} the target is
$M-R<6T^2$, or equivalently $(T-6)T^2<R$. The variable $U$
measures the effect of the smaller summand in Theorem~\ref{C}.

Theorem~\ref{A} is immediate for $T\le6$, since $R>0$.
For $6<T\le151/25$ the product $abc$ has an odd prime divisor as
well as $2$, and
\[
 (T-6)T^2\le(151/25-6)(151/25)^2<\log6\le R.
\]
Henceforth suppose $T\ge151/25$, so in particular $c>9$.
We shall use \eqref{master} in two ways. For the original triple
we average over $r=b,c$, taking advantage of the fact that $b\ge c/2$.
For the triple obtained from $b^2+4ac=(a+c)^2$, we take only $r=z$.
Giving the square the largest weight will allow a weaker restriction
on the size of the auxiliary primes.

In both cases we must control $S_\ell^*$, the part omitted from
$S$ when $\ell=p$ or $\ell\mid u_p$. We do this by averaging over
a set $\mathcal L$ of $m$ distinct primes $\ell\ge u$, with $u\ge17$.
Here $u$ is a lower bound for the auxiliary primes, while $u_p$ is
the exponent defined in Section~\ref{sec:orders}.

Write $\overline A,\overline B,\overline G,\chi$ for the means of
$A_\ell,B_\ell,G_\ell,\log\ell$ over $\mathcal L$, respectively.
Substituting \eqref{frbound} into \eqref{master} and averaging gives
$R_P$ the coefficient $P_0=\overline A+\overline B/2$.
We retain $t=1/(3N)$ and $k=2^{\lfloor n/2\rfloor}$ from
Section~\ref{sec:average}.

\subsection{The original triple}
Take $(x,y,z)=(a,b,c)$, so $R_P=R$ and $z=c>9$. Averaging the
choices $r=b,c$ gives weights $(t,w,w)$, where $w=(1-t)/2$.
In the next estimate $\beta$ accounts for omitted primes and
$f$ for the fractional parts in \eqref{frbound}.
\begin{prop}\label{orig}
Let $\beta=2u/(m(u-1))$ and suppose that
\[
 m\ge8,\qquad u^3\log 2>M,\qquad u^2\log u>M,\qquad
 \beta w\le t .
\]
With $f=k/(2N)+1/(2k)$ we have
\begin{equation}\label{original}
 (P_0-\beta w)R\ge (1-\beta)(1-t)M-\overline G
   -\overline B f M-w(5\log2+\chi).
\end{equation}
For $N=2,4$ one may instead take $P_0=\overline A+\overline B$ and $f=0$.
\end{prop}
\begin{proof}
Average \eqref{master} over $r=b,c$. In this proof $S$, $S_\ell^*$
and $\sigma_p$ denote the corresponding averages, so $\sigma_p=t$
for $p\mid a$ and $\sigma_p=w$ for $p\mid bc$.
For either choice of $r$ we have $\log r\le M$ and $\log(P/r)\le2M$,
so \eqref{frbound} gives $\sfracsum_\ell\le R/2+fM$.
The alternative in the statement follows by using
$\sfracsum_\ell\le R$ throughout.
Averaging over $\mathcal L$ therefore gives
\[
 S-\av_{\ell\in\mathcal L}S_\ell^*
 \le P_0R+\overline G+\overline B f M.
\]

To estimate the omissions, separate one copy of each prime
from the higher powers counted by $S$. Put
\[
 R_\sigma=\sum_{u_p>0}\sigma_p\log p,\qquad
 S-R_\sigma=\sum_{u_p>0}\sigma_p(u_p-1)\log p .
\]
Fix $p$ with $u_p>0$. Since $u_p\log p\le M<u^3\log2$,
at most two members of $\mathcal L$ divide $u_p$.
If $p\in\mathcal L$, then $u_p\log u\le M<u^2\log u$,
so at most one member divides $u_p$. Even counting $\ell=p$,
there are at most two omissions.

For $u_p\ge u$ the two possible omissions together contribute
a mean of at most
\[
 \frac2m\sigma_p u_p\log p
 \le\beta\sigma_p(u_p-1)\log p .
\]
For $0<u_p<u$ only $\ell=p$ can omit the term.
Write $u_p=(u_p-1)+1$. The first part is covered by the same
upper bound since $1/m\le\beta$, and the extra unit contributes
at most $w\log\ell$ for that $\ell$. Thus
\[
 \av_{\ell\in\mathcal L} S_\ell^*
 \le\beta(S-R_\sigma)+w\chi .
\]

Combining the two estimates for the averages gives
\[
 (1-\beta)S+\beta R_\sigma
 \le P_0R+\overline G+\overline B fM+w\chi .
\]
To obtain a lower bound for $R$ we estimate the left side from below.
The factor removed at $2$ in forming the hatted entries is at most
$16$ and its weight is at most $w$. Since $b\ge c/2$, this gives
\[
 S\ge t\log a+w\log(bc)-4w\log2
 \ge (1-t)M+t\log a-5w\log2.
\]
Only $2$ can disappear from the radical. Decreasing the weight
from $w$ to $t$ at primes dividing $a$ subtracts at most
$(w-t)\log a$, whence
\[
 R_\sigma\ge w(R-\log2)-(w-t)\log a .
\]
As $\beta<1$, these estimates yield
\begin{align*}
 (1-\beta)S+\beta R_\sigma
 &\ge (1-\beta)(1-t)M+\beta wR\\
 &\quad +(t-\beta w)\log a-(5-4\beta)w\log2 .
\end{align*}
Since $\beta w\le t$ and $\log a\ge0$, we can drop the term
in $\log a$. Comparing with the upper bound for
$(1-\beta)S+\beta R_\sigma$ and moving $\beta wR$ to the other
side gives \eqref{original}.
\end{proof}

\subsection{The quadratic substitution}
Put $d=a+c$. To obtain a primitive triple from $b^2+4ac=d^2$,
let $g=\gcd(b^2,4ac)$. Since $\gcd(b,ac)=1$, we have $g=1$
for odd $b$ and $g=4$ for even $b$. Take
\[
 (x,y,z)=g^{-1}(b^2,4ac,d^2),\qquad r=z .
\]
Thus $z\ge c^2/4>9$, as required in Section~\ref{sec:comparison}.
The square $z$ receives weight $1-2t$ and contributes nearly
$2\log d$ to the height. The logarithmic radical, however,
increases by at most $\log\rad(d)$. To compare the two, write
\[
 Q=\log d-\log\rad(d),\qquad
 2\log d-\log\rad(d)=\log d+Q.
\]
Since $\log d>M$, we can use $Q$ to cover losses at repeated
prime factors of $d$. The next estimate retains $U$ for
Theorem~\ref{C}. For the uniform bound in Theorem~\ref{A} we shall
use its simpler form with $U$ replaced by $M$.

\begin{prop}\label{quad}
Suppose $m\ge12$ and $u^3\log2>2M+1$.
Put $\delta=k/N+1/(2k)$.
Then
\begin{align}
 M-R\le{}& tU+\frac{4M-U+\log4}{Nm}
       +6\log2+2\chi+\overline G \notag\\
 &+(P_0-1)(R+M+0.41)+\overline B\delta(M+1).
 \label{quadratic}
\end{align}
The estimate also holds with $U$ replaced by $M$ in the first line.
\end{prop}
\newpage
\begin{proof}[Proof of Proposition~\ref{quad}]
We first compare the two radicals. As $2\mid abc$, every prime
dividing $P$ that does not already divide $abc$ divides $d$.
The saving $Q$ has the prime-by-prime expansion
\[
 Q=\sum_{p\mid d}(v_p(d)-1)\log p .
\]
Since $c<d\le3c/2$ and $\log(3/2)<0.41$, we obtain
\[
 R_P\le R+\log\rad(d)=R+\log d-Q\le R+M+0.41 .
\]

We compare the contribution of the square to $S$ with the
increase in the radical. Removing the factor $g$ and then passing
to the hatted entries gives
\[
 \log\widehat z\ge2\log d-6\log2,\qquad
 \log(\widehat x\widehat y)\ge4M-U-8\log2.
\]
Indeed, $xy=4acb^2/g^2$, $b\ge c/2$ and $\log a=M-U$,
and passing to the hatted entries removes at most a factor of $16$
from their product. Since $S=t\log(\widehat x\widehat y)+(1-2t)\log\widehat z$,
\begin{align*}
 S-R_P\ge{}&M-R-tU+Q\\
 &+(1-4t)(\log d-M)-(6-4t)\log2.
\end{align*}
Since $d>c$ and $1-4t>0$, we may discard the term in $\log d-M$.
In particular,
\begin{equation}\label{saving}
 S-R_P\ge M-R-tU+Q-6\log2 .
\end{equation}
For the fractional parts, use $\log(xy)\le4M-U+\log4\le4(M+1)$,
$\log z\le2(M+1)$ and $\log\rad(z)\le\log d\le M+1$ in
\eqref{frbound}. This gives $\sfracsum_\ell\le R_P/2+\delta(M+1)$.

It remains to bound the omitted terms. For $p\nmid z$ the small
weight $t$ will suffice. For $p\mid z$ we will need the individual
summands of $Q$.

Since $x,y\le z$ and
$\log z\le2M+2\log(3/2)<2M+1$, every positive $u_p$ is less than
$u^3$. It can therefore be divisible by at most two members of
$\mathcal L$. Including $\ell=p$, there are at most three omissions.
For $p\nmid z$ the weight is $t$, so the total mean loss from these
primes is at most $3t\log(xy)/m$.

For $p\mid z$ with $u_p>0$ the weight is $1-2t$. Write $e=v_p(d)$,
so $u_p\le2e$. If $e\ge2$, then
\[
 \frac{3(1-2t)u_p}{m}\le\frac{6e}{m}\le e-1 ,
\]
where the last inequality uses $m\ge12$. Thus the contribution
of this prime to the mean loss is at most its summand in $Q$.
If $e=1$ then $u_p\le2$, so only $\ell=p$ can omit the term.
For each $\ell$ this costs at most $2\log\ell$, hence at most
$2\chi$ on average. Combining the three cases gives
\[
 \av_{\ell\in\mathcal L}S_\ell^*
 \le\frac{4M-U+\log4}{Nm}+Q+2\chi .
\]
On averaging \eqref{master} and subtracting $R_P$, we obtain
\[
 S-R_P\le(P_0-1)R_P+\overline G+\overline B\delta(M+1)
              +\av_{\ell\in\mathcal L}S_\ell^*.
\]
The saving $Q$ in the lower bound \eqref{saving} cancels the $Q$
in our upper bound for the mean loss.
Using $R_P\le R+M+0.41$ now gives \eqref{quadratic}.
The coefficient of $U$ is $t-1/(Nm)\ge0$ and $U\le M$, proving the
last assertion.
\end{proof}
\newpage
\section{The dependence on the smaller summand}\label{sec:asym}

To prove Theorem~\ref{C} we keep $U=\log(c/a)$ in \eqref{quadratic}
and choose $N$ and the auxiliary primes in terms of $M$ and $U$.
We first need a bound for $G_\ell$, in particular for the sum
$\cost(E)$ in \eqref{eq:G}, where $E=3N\ell$.

\subsection{The local sum}
For $p\le E+1$ the term with $i=1$ in the definition of $c_p(E)$ is
at least as large as the one with $i=0$. Starting at $i=1$, each
further step adds $1-(p-1)p^i/E$. These increments decrease with $i$,
so we take precisely the positive ones. Thus
\begin{equation}\label{cpid}
 c_p(E)=\frac{1}{p-1}+1-\frac{p}{E}
       +\sum_{j\ge1}\left(1-\frac{(p-1)p^j}{E}\right)_+ .
\end{equation}
For $p>E+1$ we have $c_p(E)=0$.

Write $\vartheta(x)=\sum_{p\le x}\log p$. We use the bounds of
Rosser and Schoenfeld \cite[Theorems~9 and 10]{RS},
\begin{equation}\label{RS}
 \vartheta(x)\le1.017x\quad(x>0),\qquad
 \vartheta(x)\ge0.95x\quad(x\ge1427).
\end{equation}
The terms of order $E$ in the sum come from
\[
 \sum_{p\le E+1}(1-p/E)\log p
 =\frac1E\int_0^{E+1}\vartheta(x)\,dx-\frac{\vartheta(E+1)}E .
\]
The terms with denominator $p-1$ contribute at most
$\log(E+1)\sum_{j\le E}1/j$. In the last sum in \eqref{cpid},
a positive term requires $p\le\sqrt E+1$, and for each such $p$
there are at most $\log E/\log p$ positive terms. Consequently
\begin{equation}\label{eq:cost}
 \cost(E)\le
 \log(E+1)(1+\log E)+\frac{1.017(E+1)^2}{2E}
       +(\sqrt E+1)\log E .
\end{equation}
In particular, \eqref{eq:G} gives $G_\ell=O(N\ell)$ uniformly in $N$ and $\ell$.

\subsection{Choice of the degree and the auxiliary primes}
\begin{proof}[Proof of Theorem~\ref{C}]
We may assume $R<M$. Take all primes in $(X,2X]$, where
$2M^{1/3}\le X\le M$. For sufficiently large $M$, \eqref{RS} gives
\[
 m\ge \frac{\vartheta(2X)-\vartheta(X)}{\log(2X)}
   \ge \frac{0.883X}{\log(2X)} .
\]
Thus $m\ge12$ and $X^3\log2>2M+1$, so we can take $u=X$ in
Proposition~\ref{quad}. Both $P_0-1$ and $\overline B$ are $O(1/X)$,
while $\delta\le2$ and $\overline G=O(NX)$. The bound for $m$ gives
$M/(Nm)=O(M\log M/(NX))$, and $\chi\le\log(2X)$. Thus for some
$K_1>0$ independent of the triple, $X$ and $N$, we have
\begin{equation}\label{asymchoice}
 M-R\le K_1\left(\frac UN+\frac MX+NX+\frac{M\log M}{NX}+\log M\right).
\end{equation}

To keep $M/X$ and $NX$ of order $V$, we need $X$ of order $M/V$
and $N$ of order $V^2/M$. The terms $U/N$ and $M\log M/(NX)$
then suggest the conditions $V^3\ge UM$ and $V^2\ge M\log M$.
Accordingly, set
\[
 V=\max\{\sqrt{M\log M},(UM)^{1/3}\},\qquad X=2M/V,
\]
and choose the power of two $N$ in $[V^2/M,2V^2/M)$.
For large $M$ we have $V^2/M\ge\log M$ and $2\le V\le M^{2/3}$
uniformly for $0<U\le M$. Thus $N\ge2$ and $X$ lies in the prescribed
range. Since $2V\le NX<4V$, the five terms in parentheses
in \eqref{asymchoice} are bounded above by
$V,V/2,4V,V/2,V$, respectively, with strict inequality for $NX$.
It follows that $M-R<7K_1V$. This gives Theorem~\ref{C} with $K=7K_1$,
since the threshold for $M$ is independent of $U$.
\end{proof}

\subsection{Triples with few small prime factors}
We now use the restricted sum in Lemma~\ref{ram}. A single prime
$\ell$ will suffice if we choose it large enough to avoid omissions.
The choices below give $E<6(\log c)^2$ for large $c$, so only primes
up to $6(\log c)^2+1$ can contribute to $\cost(E)$. In this subsection
alone, $k$ counts primes dividing $abc$ up to this cutoff.

\begin{prop}\label{prop:support}
Let $a,b,c$ be coprime positive integers satisfying $a+b=c$. Put
\[
 k=\#\{p\text{ prime}:p\mid abc,\ p\le 6(\log c)^2+1\}.
\]
Then
\[
 c<\rad(abc)(4\log c)^{2k+14}.
\]
\end{prop}
\begin{proof}
As before take $a\le b$ and write $M=\log c$, $R=\log\rad(abc)$.
The prime $2$ is counted in $k$. On $[\log2,90]$ the concave
function $16\log(4M)-M$ is positive at both endpoints. This proves
the result for $M\le90$, so we may assume $M>90$ and $R<M$.

Choose a power of two $N=2^n$ in $[M/8,M/4)$.
We need a prime $\ell$ in $(2M,8M]$ which does not divide $abc$.
For $M\ge200$ this follows from \eqref{RS}, since
\[
 \vartheta(8M)-\vartheta(2M)\ge5.566M>R.
\]
For $90<M\le200$ the interval contains $[401,613]$. Trial division
by primes up to $23$ gives $34$ primes in this interval, and
$34\log401>200$.

Apply \eqref{master} to $(x,y,z)=(a,b,c)$ with $r=c$.
Every positive $u_p$ is at most $M/\log2<\ell$, and $\ell\nmid abc$.
Thus $S_\ell^*=0$. Using $b\ge c/2$ and $t=1/(3N)$ we get
\[
 S\ge M-t(M+\log2)-4\log2>M-5.5,\qquad \sfracsum_\ell\le R .
\]
By Lemma~\ref{ram} the sum defining $\cost(E)$ may be restricted
to $p\mid6\ell abc$. Since $E=3N\ell<6M^2$, only the $k$ primes
in the statement and possibly $3$ and $\ell$ can contribute.

For a positive term choose a maximizing index $i\ge1$. Comparing it
with its two neighbours gives
$(p-1)p^{i-1}\le E\le(p-1)p^i$.
The right inequality gives $c_p(E)\le i$ and the left gives
$p^i\le 2E$. Hence
\[
 c_p(E)\log p\le\log(2E)<2\log M+\log12.
\]
Using $2M<\ell\le8M$ and $N<M/4$ we also have
\begin{align*}
 A_\ell&\le1+2.04/M,\qquad (A_\ell+B_\ell-1)R<4.04,\\
 \log\pi+(7n-1)\log2+3\log(3\ell)&<10\log M+0.29.
\end{align*}
Substitution in \eqref{master} gives
\[
 M-R<9.54+(1+2.04/M)
 \bigl((2k+14)\log M+(k+2)\log12+0.29\bigr).
\]
Subtract $(2k+14)\log M$ from both sides. For fixed $k$ the remaining
right side decreases with $M$, since both $1/M$ and $(\log M)/M$ do.
At $M=90$ it is less than $2.746k+16.35<(2k+14)\log4$.
Exponentiating proves the result.
\end{proof}
\section{The explicit constant}\label{sec:explicit}

Recall that $M=T^3=\log c$ and $R=\log\rad(abc)$.
To prove Theorem~\ref{A} we must show that $(M-R)/T^2<6$.
We treated $T\le151/25$ at the start of Section~\ref{sec:triples}.
For $T\ge1100$ one choice of prime interval, scaled with $T$, will
suffice. For the remaining range we keep the primes fixed on each
of $24$ intervals. This makes it possible to check the desired
inequality at the endpoints alone.

\subsection{Large heights}\label{sec:large}
Suppose $T\ge1100$ and $R<M$. Choose the unique power of two $N$
for which $s=N/T$ lies in $[0.13,0.26)$. In \eqref{quadratic} the
terms $M/\ell$ and $N\ell$ have the same size when
$\ell=\sqrt{M/N}$. We therefore put
\[
 X=T/\sqrt s,\qquad \mathcal L=\{\ell\text{ prime}:2.3X<\ell\le3.4X\}.
\]
Here $N\ge256$, $X>2157$, $\ell>4900$ and
$E=3N\ell>6.9\sqrt s\,T^2>3\cdot10^6$.
For both parities of $n$, the choice $k=2^{\lfloor n/2\rfloor}$ gives
$\delta\le1.5/\sqrt N\le0.09375$.
By \eqref{RS},
\[
 m\ge\frac{(0.95\cdot3.4-1.017\cdot2.3)X}{\log(3.4X)}
   =\frac{0.8909X}{\log(3.4X)}>200 ,
\]
since $X/\log(3.4X)$ is increasing for $X\ge2157$.
Also $(2.3X)^3\log2>2M+1$. We may thus use
Proposition~\ref{quad} with $U$ replaced by $M$.

We first bound the local contribution. We have $A_\ell<1.001$ and
$(7n-1)\log2+3\log(3\ell)\le10\log E$. By \eqref{eq:cost},
\begin{equation}\label{bigcost}
 G_\ell\le0.52E=1.56N\ell .
\end{equation}
Indeed, on dividing by $E$, each term in the upper bound
\[
 1.001\left(\log\pi+10\log E+\log(E+1)(1+\log E)
       +\frac{1.017(E+1)^2}{2E}+(\sqrt E+1)\log E\right)
\]
is decreasing in this range. At $E=3\cdot10^6$, using
$\log(E+1)<15$ and $\sqrt E<1733$ gives a ratio below $0.519$.

Next replace $R$ by $M$ on the right of \eqref{quadratic}.
Since $D_\ell\ge\ell^2$, the coefficient of $M$ in the second line
is the mean of quantities bounded by
\[
 2(A_\ell-1)+B_\ell(1+\delta)
 \le\frac{12+24/\ell+4\delta}{\ell}<\frac{12.42}{\ell}.
\]
Write $\lambda=\ell/X$. Before taking the mean, combine this
contribution with \eqref{bigcost} and divide by $T^2$. Their sum is at most
\[
 \frac{12.42M/\ell+1.56N\ell}{T^2}
 =\sqrt{s}\,(12.42/\lambda+1.56\lambda)<9\sqrt{s}.
\]
The expression in parentheses is convex in $\lambda$ and is less
than $9$ at both endpoints of $[2.3,3.4]$.

Of the terms still to be estimated in \eqref{quadratic}, we set aside
$tM+3M/(Nm)$ for the last step. Since $\ell<10T$, we have $\chi\le\log(10T)$. Using
$\overline B\le4/4900$ and $P_0-1<0.002$, we get
\[
 \frac{\log4}{Nm}+6\log2+2\chi+0.41(P_0-1)+\overline B\delta
 <10+2\log(10T).
\]
After division by $T^2$ the right side is decreasing and is less
than $0.001$ at $T=1100$. Finally, the terms $tM+3M/(Nm)$, divided
by $T^2$, give $(1/3+3/m)/s$. Combining the three bounds yields
\[
 \frac{M-R}{T^2}
 \le\left(\tfrac13+\tfrac3{200}\right)s^{-1}+9\sqrt s+0.001<5.94.
\]
The last upper bound follows by convexity in $\sqrt s$ and evaluation
at $s=0.13$ and $s=0.26$.

\newpage
\subsection{The remaining heights}\label{sec:finite}
Suppose $151/25\le T\le1100$. In Table~\ref{tab:windows} each row
gives the degree $N$ and the number $m$ of auxiliary primes in
$[u,v]$. We use every prime in this interval. The first row starts
at $T=151/25$ and each subsequent row starts at the preceding right
endpoint. For example, row $18$ covers $219\le T\le262$.

\begin{table}[!ht]
\caption{Parameters for the finite part of Theorem~\ref{A}.}\label{tab:windows}
\centering
\renewcommand{\arraystretch}{1.16}
\begin{tabular}{@{}rrrrr@{\hspace{2.5em}}rrrrr@{}}
\toprule
Row & $T_{\rm right}$ & $N$ & $[u,v]$ & $m$ & Row & $T_{\rm right}$ & $N$ & $[u,v]$ & $m$\\
\midrule
 1 & 8 & 2 & $[17,43]$ & 8 & 13 & 105 & 16 & $[439,1153]$ & 107\\
 2 & 11 & 2 & $[23,71]$ & 12 & 14 & 126 & 16 & $[563,1613]$ & 153\\
 3 & 15 & 2 & $[37,151]$ & 25 & 15 & 130 & 16 & $[593,1949]$ & 189\\
 4 & 21 & 4 & $[53,139]$ & 19 & 16 & 169 & 32 & $[617,1181]$ & 82\\
 5 & 29 & 4 & $[79,283]$ & 40 & 17 & 219 & 32 & $[1019,1987]$ & 130\\
 6 & 36 & 4 & $[101,523]$ & 74 & 18 & 262 & 32 & $[1567,3089]$ & 196\\
 7 & 43 & 8 & $[131,389]$ & 46 & 19 & 340 & 64 & $[1321,2237]$ & 117\\
 8 & 51 & 8 & $[163,541]$ & 63 & 20 & 442 & 64 & $[2153,3767]$ & 200\\
 9 & 61 & 8 & $[211,797]$ & 93 & 21 & 574 & 128 & $[2017,3109]$ & 138\\
10 & 69 & 8 & $[251,1033]$ & 121 & 22 & 746 & 128 & $[3271,5087]$ & 219\\
11 & 75 & 16 & $[277,773]$ & 79 & 23 & 969 & 128 & $[5557,8623]$ & 341\\
12 & 88 & 16 & $[347,887]$ & 86 & 24 & 1100 & 256 & $[4421,6427]$ & 236\\
\bottomrule
\end{tabular}
\end{table}

Suppose, to the contrary, that $R\le M-6T^2$. With the primes fixed in each row, we shall reduce this
supposition to a comparison of an affine function of $M$ with a
multiple of $M^{2/3}$.

\medskip
\noindent\textit{Rows 1--15, ending at $T=130$.}\enspace
Write $Y(M)$ for the right side of \eqref{original} and put
$D=P_0-\beta w$. For $N=2,4$ take the alternative values of $P_0$
and $f$ in Proposition~\ref{orig}. Since $D>0$, our supposition
implies $Y(M)\le DR\le D(M-6T^2)$. It therefore suffices to prove
\begin{equation}\label{firsttest}
 DM-Y(M)<6D M^{2/3}.
\end{equation}

\noindent\textit{Rows 16--24, starting at $T=130$.}\enspace
Let $Z(M)$ be the right side of \eqref{quadratic} with $U=R=M$.
There $R$ has coefficient $P_0-1>0$. Using $R\le M-6T^2$ instead
of $R\le M$ gives
\[
 6T^2\le M-R\le Z(M)-6(P_0-1)T^2 .
\]
Thus it suffices to prove
\begin{equation}\label{secondtest}
 Z(M)<6P_0 M^{2/3}.
\end{equation}

In each row the parameters are fixed. The right side minus the left
side of either test is a concave function of $M$, being a positive
multiple of $M^{2/3}$ minus an affine function. Positivity at the
two endpoints therefore gives positivity throughout the interval.
The size conditions on $u$ are strongest at the right endpoint.

Appendix~\ref{app:finite} gives the rounding bounds for the $48$
comparisons. The largest upper bound occurs in row $18$ at $T=262$
and is less than $5.991$. This completes the proof of Theorem~\ref{A}.
\hfill$\square$

\begin{proof}[Proof of Corollary~\ref{B}]
Fix $\eps>0$ and write $T=(\log c)^{1/3}$. By Theorem~\ref{A},
\[
 \log c-(1+\eps)\log\rad(abc)
 <6(1+\eps)T^2-\eps T^3.
\]
The cubic on the right has derivative $3T(4(1+\eps)-\eps T)$,
so its maximum on $T\ge0$ occurs at $T=4(1+\eps)/\eps$ and equals
$32\eps^{-2}(1+\eps)^3$. Exponentiating gives the result.
\end{proof}
\clearpage
\appendix
\section{Verification of the endpoint inequalities}\label{app:finite}

For each row of Table~\ref{tab:windows}, we check the prime count and
the hypotheses of Proposition~\ref{orig} or \ref{quad} at the right
endpoint. At each of the two endpoints we set $M=T^3$ and check
\[
 \begin{aligned}
   (M-Y(M)/D)/T^2 &<6 &&\text{for rows 1--15, by \eqref{firsttest}},\\
   Z(M)/T^2-6(P_0-1) &<6 &&\text{for rows 16--24, by \eqref{secondtest}}.
 \end{aligned}
\]
The parameters change from row to row, so a shared endpoint is tested twice.

\subsection{The first row}
Here $151/25\le T\le8$, $N=2$ and the eight primes in $[17,43]$ give
$t=1/6$, $w=5/12$ and $\beta=17/64$. Thus $\beta w<t$.
Both $17^3\log2$ and $17^2\log17$ exceed $8^3$. For $\ell=17$,
$E=102$ and the maximum for $p=2$ occurs at $i=7$, since
$2^6<102<2^7$. Thus $c_2(102)=8-128/102$. Summing over $p\le103$
gives $\cost(102)<54.501660$. Averaging over the eight auxiliary
primes gives
\[
 \overline A<1.163421,\quad \overline B<0.145435,\quad
 \overline G<129.841107,\quad \chi<3.350015 .
\]
With $P_0=\overline A+\overline B$ and $f=0$, we evaluate
$(M-Y(M)/D)/T^2$ using the bounds before rounding for display.
Rounding the results upwards gives $5.990405$ at $151/25$
and $5.644180$ at $8$.

\subsection{Bounds for logarithms}
Put $S_0=10^{10}$. For an integer $q\ge1$, write $q=2^i x$ with
$1\le x<2$. For $y=(x-1)/(x+1)$, a geometric bound on the tail gives
\[
 0\le\log x-2\sum_{j=0}^9\frac{y^{2j+1}}{2j+1}
 \le \frac{9}{84\cdot3^{21}}<S_0^{-1}.
\]
The same bound holds for $x=2$. Rounding each scaled term down
loses at most ten units in total, and the tail costs at most one
more. Since $\log q=i\log2+\log x$, adding $11(i+1)$ to the lower
bound for $S_0\log q$ gives an upper bound.
The degree-nine alternating expansion of
$4(\arctan(1/2)+\arctan(1/3))$ and the degree-seven exponential sum
give $\pi<3.142<\exp(1.145)$.

\subsection{Summing the local terms}
We sieve the primes up to $1+\max 3Nv$ over the rows. In \eqref{cpid}
the first three terms together are nonnegative for $E\ge p-1$.
Each later term enters at $E=(p-1)p^j$. Each active contribution
therefore has the form $(\alpha-\gamma/E)\log p$ with nonnegative
coefficient. Use the same upper bound for $S_0\log p$ in both products.
Rounding the constant terms upwards and summing gives $b-d/E$ with
$d$ exact. Hence $S_0\cost(E)\le b-\lfloor d/E\rfloor$.

\subsection{Directions of rounding}
We use lower bounds for the logarithms in the conditions on $u$
and upper bounds for $\overline A,\overline B,\overline G,\chi$.
In \eqref{firsttest} this bounds $D$ from above and $Y(M)$ from below.
We check that the latter bound is positive. Since $D\ge1-\beta w>0$,
we obtain a lower bound for $Y(M)/D$. In \eqref{secondtest} we set
$U=M$ and $R=M-6T^2$ in \eqref{quadratic} before rounding, so that
the coefficient of $P_0-1$ is positive.

\subsection{Independent check}
Of the $48$ upper bounds, the largest occurs in row $18$ at $T=262$.
Rounded upwards, it is $5.990665262242$. A second program \cite{software}
evaluates the maximum defining $c_p(E)$ directly and uses a different
series for logarithms. At this endpoint it gives the interval
$[5.990665214461,5.990665214462]$.
\clearpage
\bibliographystyle{plain}
\bibliography{effective-abc}
\end{document}